\documentclass[11pt]{article}

\usepackage[T1]{fontenc}
\usepackage[utf8]{inputenc}
\usepackage{lmodern}
\usepackage[margin=1in]{geometry}
\usepackage{amsmath,amssymb,amsthm,mathtools}
\usepackage{microtype}
\usepackage[hidelinks]{hyperref}
\usepackage{xcolor}

\newtheorem{theorem}{Theorem}[section]
\newtheorem{lemma}[theorem]{Lemma}
\newtheorem{proposition}[theorem]{Proposition}
\newcommand{\vol}{\operatorname{vol}}
\newcommand{\cC}{\mathcal C}
\newcommand{\cM}{\mathcal M}
\newcommand{\E}{\mathbb{E}}

\title{An Improved Lower Bound \\ for \\ Hajnal’s Triangle-Free Game}

\author{
Pawe{\l} Pra{\l}at\\
{\small Department of Mathematics} \\
{\small Toronto Metropolitan University} \\
{\small Toronto, ON, Canada} \\
\and Jacques Verstra\"{e}te\\
{\small Department of Mathematics} \\
{\small University of California}\\
{\small San Diego, CA, USA}
}

\date{}

\begin{document}
\maketitle
\vspace{-1.5em}

\begin{abstract}
We study the extremal variant of Hajnal's triangle-free game.
Two players alternately add edges to an initially empty graph
on $n$ vertices while preserving triangle-freeness, until no
legal move remains. One player aims to maximize the number of
moves, while the other aims to minimize it. Writing $g(n)$ for
the score under optimal play, we prove that
\[
  g(n)\ge \left(\frac{1}{192}-o(1)\right)
  \frac{n(\log_2 n)^2}{\log_2\log_2 n}
\]
for either starting player. This improves the lower bound of
order $n\log n$ established by F\"uredi, Reimer, and Seress.
The proof combines a counting argument for graphs generated by
the maximizing player with an encoding bound for graphs
contained in sparse maximal triangle-free graphs. 

\end{abstract}
\section{Introduction}\label{sec:introduction}

In Hajnal's triangle-free game, two players start with the empty graph on a fixed set of $n\ge 3$ vertices and alternately add an edge. The player who first creates a triangle loses; all selected edges belong to the same graph, irrespective of which player added them~\cite{Seress1992}. Equivalently, the players must preserve triangle-freeness, and the player with no legal move loses. The original question asked by Hajnal was to determine which player has a winning strategy as a function of $n$.

For $3\le n\le 16$, the first player wins precisely when $n\in\{6,10,12,13,14,15,16\}$, while the second player wins for $n\in\{3,4,5,7,8,9,11\}$. The cases up to $n=11$ were known by the early 1990s. Computer-assisted arguments subsequently settled $n=12$, due to Cater, Harary, and Robinson~\cite{CaterHararyRobinson2001}; $n=13,14,15$, due to Pra{\l}at~\cite{Pralat2010}; and $n=16$, due to Gordinowicz and Pra{\l}at~\cite{GordinowiczPralat2012}.

\bigskip

F\"uredi, Reimer, and Seress~\cite{FurediReimerSeress1991} introduced an extremal variant of Hajnal's triangle-free game. As before, starting from the empty graph on $n$ vertices, two players alternately add edges while preserving triangle-freeness, and the game ends when the resulting graph is maximal triangle-free. We call the players Red and Blue: Red adds red edges and aims to maximize the total number of moves, whereas Blue adds blue edges and aims to minimize it. The colours record only which player added each edge; triangles are forbidden regardless of their edge colours. The score is the number of edges in the final graph, equivalently the number of moves played. For either fixed choice of starting player, we write $g(n)$ for this score under optimal play, leaving the starting convention implicit. All results mentioned in this paper apply to both starting conventions. 

Our focus is on the asymptotic behaviour of $g(n)$ as $n\to\infty$, and all asymptotic notation is understood with respect to this limit. Despite its appeal and its role in motivating the study of saturation games, progress on this problem has been remarkably limited. The two principal contributions are the original paper of F\"uredi, Reimer, and Seress~\cite{FurediReimerSeress1991} and the subsequent work of Bir{\'o}, Horn, and Wildstrom~\cite{BiroHornWildstrom2016}. For both versions of the game, F\"uredi, Reimer, and Seress proved that
\[
  g(n)\ge \frac{n}{2}\log_2 n -2n\log_2\log_2 n-O(n) = \left( \frac 12 - o(1) \right) n \log_2 n,
\]
establishing a lower bound of order $n\log n$. Their argument combines a matching-building strategy with an extremal estimate. Red can force the graph to contain a matching of size $\lfloor n/2\rfloor$, whose edges may have either colour. A counting argument involving the neighbourhoods of the matched vertices shows that every maximal triangle-free graph containing a matching of size $m$ has at least $(1-o(1))m\log_2 m$ edges, yielding the leading term in the bound above.

The history of the upper bound is particularly intriguing. F\"uredi, Reimer, and Seress~\cite{FurediReimerSeress1991}, as well as Seress~\cite{Seress1992}, reported that Erd{\H o}s had communicated a proof of the bound $g(n)\le n^2/5$. However, the argument was not published and appears to have been lost. As Bir{\'o}, Horn, and Wildstrom~\cite{BiroHornWildstrom2016} recount, they asked all three authors of the original paper about the proof, but none could remember it. Seress suggested that Erd{\H o}s had presented a short sketch which they all found convincing, but which had not been considered substantial enough to warrant publication. Recovering this argument was one of the motivations for their work.

Bir{\'o}, Horn, and Wildstrom~\cite{BiroHornWildstrom2016} proved the weaker bound
\[
  g(n)\le \left(\frac{26}{121}+o(1)\right)n^2,
\]
valid for either starting player. Their strategy allows Blue to force the construction of many vertex-disjoint copies of $C_5$, which then restrict the number of edges in the final graph. This improves the elementary upper bound $\lfloor n^2/4\rfloor$ supplied by Mantel’s theorem, although it falls short of Erd{\H o}s's claimed bound. The underlying idea is appealing, but their proof uses an extensive case analysis. As the authors themselves observe, it is almost certainly different from the argument Erdős had in mind.

\bigskip

In this note, we improve the lower bound from order $n\log n$ to order $n \, (\log n)^2 / \log\log n$. Our result holds for either choice of starting player.

\begin{theorem}\label{thm:main}
For either starting player,
\[
  g(n)\ge
  \left(\frac{1}{192}-o(1)\right)
  \frac{n \, (\log_2 n)^2}{\log_2\log_2 n}.
\]
\end{theorem}

\section{Lower Bound}\label{sec:lower-bound}

All logarithms in this section are to base $2$. For a graph $F$ and a set
$W\subseteq V(F)$, write
\[
  \vol_F(W)=\sum_{w\in W}d_F(w).
\]
A pair $xy$ of distinct vertices is \emph{available} in $F$ if
$xy\notin E(F)$ and $N_F(x)\cap N_F(y)=\varnothing$. Thus the available
pairs are precisely the legal next moves.

\subsection{Overview of the Argument}  

The proof compares the number of red graphs that Red can produce
against a fixed Blue strategy with the number of graphs that admit a maximal
triangle-free completion with few edges. Fix an arbitrary deterministic
strategy for Blue. Lemma~\ref{lem:preparation} allows Red to prepare
an induced red matching of size $s=n/6+O(1)$ whose endpoint set has
degree sum at most $6s$. Orienting the matching splits its endpoints into
two sets $U,V$, between which Red will play during the next phase.

Lemma~\ref{lem:availability} bounds the number of available pairs
between the endpoint sets of a matching in terms of its size and
their degree sum. We use this estimate to show that Red retains
many choices throughout a phase of $\Theta(n\log n)$ additional
moves, even while imposing a maximum-degree bound of
$O((\log n)(\log\log n))$ on its new red graph.
Counting the possible sequences of choices, and accounting for
different orders that produce the same graph,
Proposition~\ref{prop:many-prefixes} shows that at least
$2^{\Omega(n(\log n)^2)}$ distinct red graphs can arise against
the fixed Blue strategy.

We then bound how many of these graphs can have short maximal
completions. Lemma~\ref{lem:encoding} gives an upper bound on the
number of red graphs of bounded maximum degree that are contained
in some maximal triangle-free graph with at most $B$ edges.
The degree restriction allows us to discard only a small proportion
of red edges at vertices of high degree in the completion.
We encode the remaining edges using compressed neighbourhood data,
exploiting the fact that every non-edge of a maximal triangle-free
graph has a common neighbour.
When $B$ is a sufficiently small constant multiple of
$n(\log n)^2/\log\log n$, the resulting upper count is smaller
than the lower count from Proposition~\ref{prop:many-prefixes}.
Consequently, Blue cannot guarantee a terminal graph with at most
$B$ edges. Comparing the leading constants in the two counts
yields Theorem~\ref{thm:main}.



\subsection{An Availability Estimate From a Matching}


We now quantify how the degree sum at the endpoints of a matching
controls the number of available pairs between its two endpoint sets.
The following lemma gives a lower bound in terms of the matching
size, the total degree of its endpoints, and the number of
non-matching edges already present between the endpoint sets.
For example, if a matching has $q$ edges and its endpoints have
total degree $O(q)$, then the lemma guarantees $\Omega(q^2)$
available cross-pairs as $q\to\infty$. Its explicit dependence
on the degree sum will also allow us to track the supply of
available pairs as further edges are added.

The matching need not be induced, and neither endpoint set is
assumed to be independent. This generality is important for our
application: the matching supplied by Lemma~\ref{lem:preparation}
is initially induced, but subsequent moves by either player
can introduce additional edges among its endpoints.

\begin{lemma}\label{lem:availability}
Let $F$ be a triangle-free graph containing a matching of size $q \ge 1$:
\[
  \cM=\{u_iv_i:1\le i\le q\},
  \qquad U=\{u_1,\ldots,u_q\},\quad V=\{v_1,\ldots,v_q\}.
\]
Let
\[
  D=\vol_F(U\cup V),\qquad p=e_F(U,V)-q
\]
(that is, $p$ counts the edges between $U$ and $V$ outside matching $\mathcal M$), 
and let $A$ be the number of available pairs in $U\times V$. Then
\begin{equation}\label{eq:availability}
  A\ge \frac{q^2\,2^{-D/q}-q}{2}-p.
\end{equation}
\end{lemma}

\begin{proof}
For $1\le i\le q$, let
\[
  S_i=N_F(u_i),\qquad T_i=N_F(v_i),\qquad
  c_i=|S_i|+|T_i|.
\]
Since $u_iv_i$ is an edge of a triangle-free graph, $S_i\cap T_i$ is
empty. Let $J$ be the auxiliary graph on $\{1,\ldots,q\}$ in which $ij$ is an edge
if at least one of $u_iv_j$ and $u_jv_i$ has no common neighbour in $F$.
Each such cross-pair is either available or an edge of $F$ outside matching
$\cM$. Distinct edges of $J$ involve disjoint sets of cross-pairs, so
\begin{equation}\label{eq:J-count}
  e(J)\le A+p.
\end{equation}

We now obtain a lower bound on $e(J)$ using a random ordering. The idea is to use this ordering to select a random clique in $J$, with the probability of selecting an index $i$ determined by the sizes of corresponding sets $S_i$ and $T_i$. Since each selected index must be adjacent to all other selected indices, the clique property imposes constraints on their degrees in $J$. Averaging these constraints over all orderings will turn the neighbourhood-size information into a lower bound on $e(J)$.

Choose a uniformly random ordering of $V(F)$. Let $E_i$ be the event
that every vertex of $S_i$ precedes every vertex of $T_i$. Then
\[
  \mathbb P(E_i)
  =\binom{c_i}{|S_i|}^{-1} \ge \binom{c_i}{\lfloor c_i/2 \rfloor}^{-1} \ge 2^{-c_i}.
\]
(Note that one could apply a stronger lower bound of $2^{-c_i} \sqrt{c_i+1}$ for $\mathbb P(E_i)$. It would slightly improve~(\ref{eq:availability}) but it would not affect the leading constant in Theorem~\ref{thm:main}, our main result.)
If $i$ and $j$ are nonadjacent in $J$, then there are vertices
$x\in S_i\cap T_j$ and $y\in S_j\cap T_i$. These vertices are distinct, since $S_i\cap T_i = \varnothing$ (or $S_j\cap T_j = \varnothing$). Moreover, the events $E_i$ and $E_j$ would require, respectively, that $x$
precede $y$ and that $y$ precede $x$. Hence $E_i$ and $E_j$ cannot both
occur. 
Thus the random set
\[
Q=\{i\in\{1,\ldots,q\}:E_i\text{ occurs}\}
\]
induces a clique in $J$.
Whenever $Q\ne\varnothing$, each $i\in Q$ satisfies $d_J(i)+1\ge |Q|$, so
\[
\sum_{i\in Q}\frac1{d_J(i)+1}\le1.
\]
The same inequality (trivially and vacuously) holds when $Q=\varnothing$. Taking expectations gives
\[
  1 \ge \E \left[ \sum_{i\in Q}\frac{1}{d_J(i)+1} \right] = \sum_{i=1}^q\frac{ \mathbb P(E_i) }{d_J(i)+1} \ge \sum_{i=1}^q\frac{2^{-c_i}}{d_J(i)+1}.
\]
Consequently, by Cauchy--Schwarz and \eqref{eq:J-count},
\begin{align*}
  \left(\sum_{i=1}^q2^{-c_i/2}\right)^2
  &\le
  \left(\sum_{i=1}^q(d_J(i)+1)\right)
  \left(\sum_{i=1}^q\frac{2^{-c_i}}{d_J(i)+1}\right)\\
  &\le 2e(J)+q\le 2(A+p)+q.
\end{align*}
Since $x\mapsto2^{-x/2}$ is convex and $\sum_i c_i=D$, Jensen’s inequality gives
\[
  \sum_{i=1}^q2^{-c_i/2}\ge q\,2^{-D/(2q)}.
\]
Combining the last two inequalities proves \eqref{eq:availability} which finishes the proof of the lemma.
\end{proof}

\subsection{Preparing an Induced Red Matching}

We next prepare the initial position for the counting phase.
Red builds a matching by repeatedly joining two isolated vertices.
Blue may add edges between the endpoints of different matching
edges, so the resulting red matching need not be induced in the
full graph. We therefore select a sub-matching whose endpoints
span no additional edges, using a conflict graph that records
these blue connections. A counting argument yields a sub-matching
of linear size, and a bound on the number of blue edges gives
the required control of its endpoint degree sum.
Finally, Lemma~\ref{lem:availability} rules out termination
during the preparation.

\begin{lemma}\label{lem:preparation}
For all sufficiently large $n$, Red can reach a position $F_0$
immediately before a Red turn containing an induced red matching
$\cM$ of size
\begin{equation}\label{eq:s-choice}
  s=\left\lceil\frac{n-3}{6}\right\rceil.
\end{equation}
If $W$ is the set of endpoints of $\cM$, then
\begin{equation}\label{eq:initial-volume}
  \vol_{F_0}(W)\le 6s.
\end{equation}
The preparation uses at most $n+1$ moves in total.
\end{lemma}

\begin{proof}
At each of its turns, Red joins two isolated vertices whenever at least two are present. Stop immediately before a Red turn at which fewer than two isolated vertices remain, or at a terminal position if a maximal triangle-free graph is reached earlier. We will exclude the latter possibility.

Let $F$ be the graph at the stopping position, and let $p$ and $b$ be its numbers of red and blue edges. All red edges form a matching, so $p\le n/2$ and $b\le p+1$, for either starting order. In particular, the number of preparation moves is $p+b\le n+1$. 
Let $X$ be the set of the $2p$ vertices incident with red edges, and let $a$ be the number of blue edges having both endpoints in $X$. Clearly, a terminal graph cannot have two isolated vertices. Thus, in either possible stopping case, at least $n-1$ vertices are non-isolated. Every non-isolated vertex outside $X$ is incident with one of the $b-a$ remaining blue edges. It follows that
\begin{equation}\label{eq:preparation-count}
  n-1\le 2p+2(b-a)\le 4p+2-2a.
\end{equation}

Let $\Gamma$ be the conflict graph whose vertices are the $p$ red edges, with two vertices adjacent when a blue edge joins their endpoint sets. Then $e(\Gamma)\le a$. An independent set in $\Gamma$ corresponds to an induced red matching in $F$. We will use the following lower bound for $\alpha(\Gamma)$, the size of a largest independent set in $\Gamma$:
\begin{equation}\label{eq:independence}
  \alpha(\Gamma)\ge\sum_{x\in V(\Gamma)}\frac{1}{d_\Gamma(x)+1}
  \ge\frac{4p-2e(\Gamma)}{6}.
\end{equation}
For completeness, the first inequality is well-known and follows by choosing a uniformly random ordering of $V(\Gamma)$ and taking the vertices that precede all their neighbours. This gives an independent set, and a vertex of degree $k$ is selected with probability $1/(k+1)$. For the second inequality, we use the linear lower bound
\[
  \frac{1}{k+1}\ge\frac{4-k}{6}
  \qquad(k=0,1,2,\ldots).
\]
Indeed, the difference between its two sides is $\frac{(k-1)(k-2)}{6(k+1)}\ge0$. This bound is tight at $k=1,2$ and, after summation, gives the expression $4p-2e(\Gamma)$ that can be compared directly with $4p-2a$ in \eqref{eq:preparation-count}.

By \eqref{eq:preparation-count}, \eqref{eq:independence}, and the fact that $e(\Gamma)\le a$
\[
  \alpha(\Gamma)\ge \frac{4p-2e(\Gamma)}{6} \ge \frac{n-3+2a-2e(\Gamma)}{6} \ge \frac{n-3}{6}\,.
\]
Since $\alpha(\Gamma)$ is an integer, it follows that $\alpha(\Gamma)\ge s$. Choose $s$ independent vertices of $\Gamma$. The corresponding red edges form an induced matching $\cM$ in the stopping graph. If $W$ is its endpoint set, every edge from $W$ to its complement is blue, and the only edges with both endpoints in $W$ are the $s$ matching edges. Therefore
\[
  \vol(W)=2s+e(W,V(F)\setminus W)
  \le 2s+b\le 2s+\frac n2+1.
\]
Since \eqref{eq:s-choice} implies $n\le6s+3$, the last expression is at most $5s+5/2\le6s$ for $s \ge 3$.

For a contradiction, suppose that the stopping graph were terminal, that is, it is a maximal triangle-free graph. Orient the edges of $\cM$ as $u_iv_i$, with endpoint sets $U$ and $V$. Since $\cM$ is induced,  there are no non-matching edges between $U$ and $V$. Applying Lemma~\ref{lem:availability} with matching size $s$ and degree sum at most $6s$, we obtain at least
\[
  \frac{s^2\,2^{-6}-s}{2}
  =\frac{s^2}{128}-\frac s2>0
\]
available pairs for $s>64$, a contradiction. Thus preparation ends immediately before a Red turn, at a graph $F_0$ satisfying the claimed properties. 
\end{proof}

\subsection{Many Red Graphs of Bounded Maximum Degree}

Fix a graph $F_0$ with an orientation
\[
  \cM=\{u_iv_i:1\le i\le s\},\qquad
  U=\{u_1,\ldots,u_s\},\quad V=\{v_1,\ldots,v_s\}
\]
of the red matching of size $s=\lceil \frac{n-3}{6} \rceil$ supplied by Lemma~\ref{lem:preparation}, and put $W=U\cup V$. 
During the next phase, Red will play between $U$ and $V$,
subject to a cap on the degrees in its new red graph.
This restriction is needed for the encoding argument in
Lemma~\ref{lem:encoding}. To show that Red still has many
choices, we will apply Lemma~\ref{lem:availability} to the
sub-matching whose endpoints remain below the cap.
We choose the phase length and degree cap so that this
sub-matching retains all but $o(s)$ of the original matching
edges, while the availability estimate remains large
throughout the phase.

For sufficiently large $n$, define
\begin{equation}\label{eq:phase-parameters}
\begin{alignedat}{4}
  L &={} \log s
    &&={} (1+o(1))\log n,
  &\qquad \beta &={} \log L
    &&={} (1+o(1))\log\log n,\\
  \alpha &={} \frac14-\frac1\beta
    &&={} \frac14+o(1),
  &\qquad \lambda &={} 1-\frac{1}{2\beta}
    &&={} 1-o(1),\\
  R &={} \lfloor\alpha sL\rfloor
    &&={} \left(\frac{1}{24}+o(1)\right)n\log n,
  &\qquad d &={} \lceil\beta L\rceil
    &&={} (1+o(1))(\log n)(\log\log n).
\end{alignedat}
\end{equation}
For its next $R$ moves, Red selects an available pair in $U\times V$ whose endpoints both have degree less than $d$ in the graph of its \emph{new} red edges. The initial matching is not included in these degrees. Let $P$ denote the graph of the $R$ new red edges; thus $e(P)=R$ and $\Delta(P)\le d$.
The parameter $\lambda$ will serve as a lower bound on the
proportion of matching edges whose endpoints remain below
the degree cap throughout the phase.

\begin{proposition}\label{prop:many-prefixes}
Fix an arbitrary deterministic strategy for Blue. Make all choices in Red's preparation deterministically; in particular, fix graph $F_0$ and the selection and orientation of the red matching $\cM$ supplied by Lemma~\ref{lem:preparation}. For all sufficiently large $s$, Red can complete the phase just described. As Red varies its legal choices during this phase, the number $N$ of distinct graphs $P$ that can arise satisfies
\begin{equation}\label{eq:prefix-entropy}
  \log N\ge\left(\frac18-o(1)\right)sL^2
  = \left( \frac {1}{48}-o(1) \right) n \, (\log n)^2.
\end{equation}
The error term is uniform over Blue's strategy.
\end{proposition}

\begin{proof}
We first obtain a uniform lower bound on the number of eligible pairs throughout the phase. We then count ordered red histories and divide by $R!$ to obtain a lower bound on the number of distinct graphs.

Consider any position in this phase at which $j$ new red edges and $b\le j$ new blue edges have been played, where $0\le j\le R$. This includes positions immediately after either player's move. Each new edge contributes at most two to the degree sum on $W$ and $\vol_{F_0}(W) \le 6s$, so
\begin{equation}\label{eq:phase-volume}
  \vol(W)\le6s+2(j+b)\le6s+4j.
\end{equation}
Since $F_0[W]$ consists only of $\cM$, at most $j+b\le2j$ non-matching pairs in $U\times V$ have already been played.

A vertex is called saturated when its degree in the graph of new red edges is $d$. There are at most $2j/d$ saturated vertices. Discard each matching edge with a saturated endpoint. The remaining matching has size $q$, where
\begin{equation}\label{eq:retained-matching}
  q\ge s-\frac{2j}{d}
  \ge s-\frac{2R}{d}
  \ge s-\frac{2\alpha s}{\beta}
  = s \left( 1 - \frac {1}{2\beta}+\frac {2}{\beta^2} \right)
  \ge\lambda s.
\end{equation}
Every available cross-pair between the endpoints of this remaining matching is an eligible choice for Red.

Let $A_j$ denote the number of eligible pairs in the position under consideration. The retained matching has endpoint degree sum at most $6s+4j$ and at most $2j$ non-matching cross-edges. Lemma~\ref{lem:availability} therefore gives
\[
  A_j\ge
  \frac{q^2\,2^{-(6s+4j)/q}-q}{2}-2j.
\]
Since $x^2 2^{-C/x}$ is increasing on $x>0$ for every $C\ge0$, the bounds $\lambda s\le q\le s$ imply
\begin{equation}\label{eq:eligible-exact}
  A_j\ge
  \frac{\lambda^2}{2}\,s^2
  2^{-6/\lambda-4j/(\lambda s)}-\frac s2-2j.
\end{equation}
We will show that the subtracted terms are negligible uniformly over the whole phase. Note that the coefficient $(\lambda^2/2)2^{-6/\lambda} = (1+o(1)) 2^{-7}$ and so is bounded below by a positive absolute constant, and
\begin{equation}\label{eq:slack-exponent}
  \frac{4\alpha}{\lambda}
  =1-\frac{7}{2\beta-1}.
\end{equation}
Hence, since $j\le R\le\alpha sL$, the positive term in \eqref{eq:eligible-exact} is at least an absolute constant times
\[
  s^{\,2-4\alpha/\lambda}
  =s^{\,1+7/(2\beta-1)}.
\]
This is larger than $sL$ by a factor tending to infinity, because
\[
  \log\left(\frac{s^{7/(2\beta-1)}}{L}\right)
  =\frac{7L}{2\beta-1}-\beta
  = \left( \frac 72 +o(1) \right) \frac {\log n}{\log \log n} - (1+o(1)) \log \log n
  \longrightarrow\infty,
\]
as $n \to \infty$, and so the same applies to both $s/2$ and $2j \le 2 \alpha s L \le sL$. Thus there is an absolute constant $c>0$ such that, uniformly for $0\le j\le R$,
\begin{equation}\label{eq:eligible-simple}
  A_j\ge c\,s^2\,2^{-4j/(\lambda s)}.
\end{equation}
One may take, for example, $c=2^{-8}$ for all sufficiently large $s$. In particular, the game cannot terminate at any of these positions. This excludes termination immediately after a red move as well as after a blue move, and proves that Red can complete all $R$ moves of the phase.

The initial position and matching are fixed once Blue's strategy is fixed. At the next red turn after $j$ full rounds, there are at least the number of choices in \eqref{eq:eligible-simple}. Hence the number of possible ordered red histories of length $R$ is at least
\[
  \prod_{j=0}^{R-1}
  \left(c\,s^2\,2^{-4j/(\lambda s)}\right).
\]
A fixed set of $R$ red edges has at most $R!$ orderings. Each ordering determines all intervening blue replies, since Blue's strategy is deterministic. Consequently,
\begin{align}
  \log N
  &\ge 2RL-\frac{2R(R-1)}{\lambda s}
      -\log(R!)-O(R)\notag\\
  &\ge RL-\frac{2R^2}{\lambda s}-O(R\log L),
      \label{eq:entropy-calculation}
\end{align}
where we used the fact that $\log R=L+\log L+O(1)$ and so $\log(R!)\le R\log R \le RL+O(R \log L)$. Since $R=\alpha sL+O(1)$,
\[
  \log N\ge
  \left(\alpha-\frac{2\alpha^2}{\lambda}-o(1)\right)sL^2
  =\left(\frac18-o(1)\right)sL^2.
\]
All bounds depend only on $s$, so the error term is uniform over Blue's strategy.
\end{proof}

\subsection{Encoding Red Graphs with Short Maximal Completions}

We next bound the number of bipartite graphs $P$ of bounded maximum
degree that can occur inside a maximal triangle-free graph with at
most $B$ edges. The vertices outside $U\cup V$ need not be specified
in advance.
To that end we construct, from a small amount of neighbourhood data, a graph
$J$ with at most $B$ edges containing all but at most $\epsilon R$
edges of $P$. We then encode $P$ by specifying its edges inside
$J$ and its exceptional edges outside $J$.

\begin{lemma}\label{lem:encoding}
Fix disjoint labelled sets $U,V$ of size $s$, and integers $d,R,B$
such that
\[
  d\ge1,\qquad 1\le R\le\min\{B,sd,s^2\}.
\]
Let $\cC(B)=\cC_{s,R,d}(B)$ be the family of graphs
$P\subseteq U\times V$ with $e(P)=R$ and $\Delta(P)\le d$ for which
there exists a finite maximal triangle-free graph $F$ containing $P$
and satisfying $e(F)\le B$. For $0<\epsilon<1$, set
\begin{equation}\label{eq:hash-parameters}
  K=\left\lceil\frac{4dB}{\epsilon R}\right\rceil,
  \qquad
  H=\left\lceil\frac{2K^2}{\epsilon}\right\rceil.
\end{equation}
Then
\begin{align}
  \log |\cC(B)|
  \le{}&2s+2B\log\left(\frac{esH}{B}\right)
    +R\log\left(\frac{eB}{R}\right)\notag\\
    &+\epsilon R\log\left(\frac{es^2}{\epsilon R}\right)
    +O\bigl(\log(B+1)+\log(R+1)\bigr),
    \label{eq:encoding-bound}
\end{align}
where the implicit constant in the $O(\cdot)$ notation is absolute.
\end{lemma}

\begin{proof}
If the family is empty, there is nothing to prove. Otherwise fix
$P\in\cC(B)$ and one witnessing graph $F$. Write $W=U\cup V$ and let
\[
  Z=\{w\in W:d_F(w)>K\}
\]
be the set of high-degree endpoints.
Since $\sum_{x\in V(F)}d_F(x)=2e(F)\le2B$, we have
$|Z|\le2B/K$. At most
\begin{equation}\label{eq:deleted-edges}
  d|Z|\le\frac{2dB}{K}\le\frac{\epsilon R}{2}
\end{equation}
edges of $P$ are incident with $Z$.

Independently assign each vertex of the \emph{entire} graph $F$ a
label in $[H]=\{1,\ldots,H\}$ selected uniformly at random. Denote this map by $\phi$.
For each $w\in W\setminus Z$, record the set
\begin{equation}\label{eq:hashed-neighbourhood}
  S_w=\phi\bigl(N_F(w)\bigr)\subseteq[H].
\end{equation}
The neighbourhood in \eqref{eq:hashed-neighbourhood} is the full
original neighbourhood: vertices in $Z$ and vertices outside $W$
are still included as neighbours. Only the rows corresponding to
endpoints in $Z$ are omitted.

If $uv\in E(P)$ and $u,v\notin Z$, then $N_F(u)$ and $N_F(v)$ are
disjoint, since $F$ is triangle-free, and both sets have size at most
$K$. A union bound over pairs of vertices in the two neighbourhoods
therefore gives
\[
  \mathbb P(S_u\cap S_v\ne\varnothing)
  \le\frac{K^2}{H}\le\frac\epsilon2.
\]
The expected number of such edges with intersecting recorded sets is
at most $\epsilon R/2$. Thus some choice of $\phi$ has at most this
many collisions. Fix such a choice.

The data $Z$ and $(S_w)_{w\in W\setminus Z}$ determine a bipartite
graph $J$ on $U\setminus Z$ and $V\setminus Z$ by
\begin{equation}\label{eq:decoder-graph}
  uv\in E(J)\quad\Longleftrightarrow\quad
  S_u\cap S_v=\varnothing.
\end{equation}
If $uv$ is a nonedge of $F$, maximality supplies a common neighbour
$x$ of $u$ and $v$. Its label $\phi(x)$ belongs to both $S_u$ and
$S_v$, regardless of whether $x$ is in $Z$ or outside $W$. Hence
\begin{equation}\label{eq:decoder-contained}
  J\subseteq F[U\setminus Z,V\setminus Z],
  \qquad e(J)\le B.
\end{equation}
By \eqref{eq:deleted-edges} and the choice of $\phi$, all but at most
$\epsilon R$ edges of $P$ lie in $J$.

We now count descriptions from which $P$ can be reconstructed.
First record $Z$, using at most $2s$ bits. Record each $S_w$ as a row
of a $2s$ by $H$ binary incidence matrix, setting the rows indexed by
$Z$ to zero. The number of ones in this matrix is at most
\[
  \sum_{w\in W\setminus Z}|S_w|
  \le\sum_{w\in W}d_F(w)\le2B.
\]
Next record $P\cap J$ as a subset of at most $R$ of the at most $B$
edges of $J$. Finally, record $P\setminus J$ as a set of at most
$\lfloor\epsilon R\rfloor$ arbitrary pairs in $U\times V$.
The decoder reconstructs $J$ from \eqref{eq:decoder-graph} and then
recovers $P$ as the union of the last two recorded sets. The map
$\phi$ itself is not part of the description.

Only incidence matrices for which the decoded graph has at most $B$
edges are used. Counting all incidence matrices still provides an
upper bound for their number. Every $P\in\cC(B)$ has at least one
valid description, and each valid description determines a unique
$P$. Therefore
\begin{equation}\label{eq:code-count}
  |\cC(B)|\le
  2^{2s}
  \left(\sum_{k=0}^{2B}\binom{2sH}{k}\right)
  \left(\sum_{k=0}^{R}\binom{B}{k}\right)
  \left(\sum_{k=0}^{\lfloor\epsilon R\rfloor}\binom{s^2}{k}\right).
\end{equation}

We justify the ranges and estimates in this expression. Since
$R\le sd$, the definition of $K$ gives $K\ge4B/(\epsilon s)$.
If $B\le s$, then $B\le sH$ because $H\ge1$. If $B>s$, then
\[
  H\ge\frac{2K^2}{\epsilon}
  \ge\frac{32}{\epsilon^3}\left(\frac Bs\right)^2
  \ge\frac Bs.
\]
Thus $2B\le2sH$ in all cases. The other cutoffs are also no larger
than their respective ground-set sizes.

For integers $1\le k\le N$, the elementary estimate
\begin{equation}\label{eq:binomial-sum}
  \sum_{i=0}^k\binom Ni\le(k+1)\left(\frac{eN}{k}\right)^k
\end{equation}
follows from $\binom Ni\le(eN/i)^i$ and the fact that
$x\log(eN/x)$ is increasing for $0<x\le N$. The sum equals $1$
when $k=0$. Apply \eqref{eq:binomial-sum} to the three sums in
\eqref{eq:code-count}. For the last sum, the same monotonicity allows
us to replace $\lfloor\epsilon R\rfloor$ by $\epsilon R$ in the
exponent, including the case $\lfloor\epsilon R\rfloor=0$.
Taking logarithms gives \eqref{eq:encoding-bound}, with the
factors $k+1$ from \eqref{eq:binomial-sum} contributing at most
$\log(2B+1)+2\log(R+1)$ to the error term.
\end{proof}

\subsection{Comparing the Two Counts}

We now combine Proposition~\ref{prop:many-prefixes} with
Lemma~\ref{lem:encoding}. Suppose that Blue could guarantee
a terminal graph with at most $B$ edges. After fixing Blue's
strategy and Red's preparation, every red graph $P$ counted
by the proposition would admit such a completion and hence
belong to $\cC(B)$. We choose $B$ so that the encoding lemma
gives an upper bound on $|\cC(B)|$ smaller than the number
of graphs supplied by the proposition. The resulting
contradiction rules out such a Blue strategy and yields
the desired lower bound.

\begin{proof}[Proof of Theorem~\ref{thm:main}]
Use the preparation in Lemma~\ref{lem:preparation}, with $s$ as in
\eqref{eq:s-choice}, and the parameters in~\eqref{eq:phase-parameters}. Fix a constant $\mu$ with
$0<\mu<1/32$, and put
\begin{equation}\label{eq:budget}
  \epsilon=\frac1\beta,\qquad
  B=\left\lfloor\mu\,\frac{sL^2}{\beta}\right\rfloor.
\end{equation}
For sufficiently large $s$, all hypotheses of
Lemma~\ref{lem:encoding} hold. In particular, $B/R$ tends to infinity
and $R\le sd$.

We evaluate the encoding bound for these parameters. By
\eqref{eq:hash-parameters},
\begin{equation}\label{eq:alphabet-size}
  K=O\left(\beta^2\frac Bs\right),\qquad
  H=O\left(\beta^5\left(\frac Bs\right)^2\right).
\end{equation}
The implicit constants may depend on the fixed parameter $\mu$. Consequently,
\begin{align}
  2B\log\left(\frac{esH}{B}\right)
  &\le 2B\left(\log(B/s)+5\log\beta+O(1)\right)\notag\\
  &=(4+o(1))B\beta
   =(4\mu+o(1))sL^2,
  \label{eq:main-code-cost}
\end{align}
because
\[
  \log(B/s)=2\beta-\log\beta+O(1),
  \qquad \log\beta=o(\beta).
\]
The other terms in \eqref{eq:encoding-bound} are smaller:
\begin{align*}
  R\log\left(\frac{eB}{R}\right)
    &=O(sL\beta)=o(sL^2),\\
  \epsilon R\log\left(\frac{es^2}{\epsilon R}\right)
    &=O\left(\frac{sL^2}{\beta}\right)=o(sL^2),\\
  2s+O\bigl(\log(B+1)+\log(R+1)\bigr)
    &=o(sL^2).
\end{align*}
It follows that
\begin{equation}\label{eq:short-completion-entropy}
  \log|\cC(B)|\le(4\mu+o(1))sL^2.
\end{equation}

Suppose, for a contradiction, that Blue has a strategy ensuring a
terminal graph with at most $B$ edges. The game is finite and has
perfect information, so such a strategy may be taken to be
deterministic. 
Fix this strategy and make all choices in Red's preparation,
including the selection and orientation of $\cM$, deterministic.
This fixes $F_0$ and the labelled sets $U,V$ for all subsequent
choices during the red phase.
By Proposition~\ref{prop:many-prefixes}, the capped red phase can
produce at least
\[
  2^{(1/8-o(1))sL^2}
\]
distinct red graphs $P$, each with $R$ edges and maximum degree at
most $d$. For each of these graphs, continue the game to termination
while Blue follows its fixed strategy. The resulting graph is maximal
triangle-free, contains $P$, and has at most $B$ edges. Hence every
one of these graphs $P$ belongs to $\cC(B)$.

This contradicts \eqref{eq:short-completion-entropy}, since
$4\mu<1/8$ and all error terms are uniform over Blue's strategy.
Therefore Blue has no strategy forcing a terminal size at most $B$.
By backward induction in the finite game, Red has a strategy forcing
more than $B$ edges.

Since this holds for every fixed $\mu<1/32$, we obtain
\[
  g(n)\ge\left(\frac1{32}-o(1)\right)
  \frac{s(\log s)^2}{\log\log s}.
\]
Finally, $s=n/6+O(1)$, so
\[
  \frac{s(\log s)^2}{\log\log s}
  =\left(\frac16+o(1)\right)
    \frac{n(\log n)^2}{\log\log n}.
\]
This proves the theorem for either starting order.
\end{proof}

\section{Conclusions}

The main open problem remains to determine the asymptotic behaviour
of $g(n)$. Although the present result improves the lower bound,
a substantial gap remains between the known lower and upper bounds.
In particular, a fundamental question is whether
$g(n)=\Theta(n^2)$ or $g(n)=o(n^2)$.

A natural comparison is provided by random play. If both players
choose each move uniformly at random from the available pairs,
then, ignoring edge colours, we recover the classical triangle-free
process. Following early work of Erd\H{o}s, Suen, and
Winkler~\cite{ErdosSuenWinkler1995},
Bohman~\cite{Bohman2009} determined the order of magnitude of its
final number of edges. The precise asymptotic was subsequently
established independently by Bohman and
Keevash~\cite{BohmanKeevash2021} and by Fiz Pontiveros, Griffiths,
and Morris~\cite{FizPontiverosGriffithsMorris2020}: with high
probability, the process terminates after
\[
  \left(\frac{1}{2\sqrt{2}}+o(1)\right)n^{3/2}\sqrt{\ln n}
\]
moves, where $\ln$ denotes the natural logarithm.
It would be interesting to understand what happens when only one
player follows this random rule. How much can Red prolong the
game against random Blue, and how much can Blue shorten it
against random Red?

\bibliographystyle{plain}
\bibliography{references}

\end{document}